\documentclass[11pt,a4paper,reqno]{amsart}
\usepackage[T1]{fontenc}
\usepackage{titlesec}
\usepackage{mathrsfs}
\usepackage{amsmath,amssymb}
\usepackage{mathtools}
\usepackage{amsfonts}
\usepackage{latexsym,bm}
\usepackage{amsthm}
\usepackage[normalem]{ulem}
\usepackage{cite}
\usepackage{amssymb}
\usepackage{amssymb,amscd}
\usepackage{amsbsy}
\usepackage{fancyhdr,graphicx}
\usepackage{indentfirst}
\usepackage{graphics,color}
\usepackage{epsfig}
\usepackage{xcolor}

\usepackage{overpic}
\usepackage{caption}
\usepackage{subcaption}
\usepackage{multirow}
\usepackage{diagbox}
\usepackage{array}
\usepackage{makecell}
\usepackage{arydshln}
\usepackage{booktabs}
\usepackage{threeparttable}
\usepackage{tikz} 
\usetikzlibrary{patterns}
\usepackage[draft]{hyperref}
\usepackage{enumerate}
\titleformat{\section}{\normalfont\Large\bfseries}{\thesection}{1em}{}
\titleformat{\subsection}{\normalfont\large\bfseries}{\thesubsection}{0.5em}{}
\titleformat{\subsubsection}{\normalfont\normalsize\bfseries}{\thesubsubsection}{0.5em}{}
\makeatletter
\renewcommand*{\l@section}{\@tocline{1}{0pt}{1pc}{2em}{}}
\renewcommand*{\l@subsection}{\@tocline{2}{0pt}{2pc}{3em}{}}
\g@addto@macro\@adjustvertspacing{%
  \setlength{\abovedisplayskip}{8pt plus 3pt minus 2pt}%
  \setlength{\belowdisplayskip}{8pt plus 3pt minus 2pt}%
  \setlength{\abovedisplayshortskip}{8pt plus 3pt minus 2pt}%
  \setlength{\belowdisplayshortskip}{8pt plus 3pt minus 2pt}%
}
\makeatother
\AtBeginDocument{\normalsize}

\newtheorem {theorem} {Theorem}
\newtheorem {proposition} {Proposition}
\newtheorem {corollary} {Corollary}
\newtheorem {lemma}  {Lemma}

\newtheorem {definition} {Definition}
\newtheorem {problem} {Problem}
\theoremstyle{remark}
\newtheorem {remark} {Remark}
\theoremstyle{definition}

\newtheorem {conjecture} {Conjecture}[section]
\newpage
\makeatletter
\def\@settitle{\begin{center}\normalfont\Large\bfseries\@title\end{center}\par\vskip 0.5em}
\makeatother
\begin{document}

\title[The Invariant Straight Line Conjecture]
{On the Invariant Straight Line Conjecture}

\author[R. Tian]{Renhao Tian}
\address{School of Mathematics (Zhuhai), Sun Yat-sen University, Zhuhai 519082, Guangdong, P. R. China}
\email{tianrh5@mail.sysu.edu.cn}

\author[S. Zhang]{Shiwen Zhang}
\address{Department of Mathematics, Southern University of Science and Technology, Shenzhen 518055, Guangdong, P.R. China}
\email{12431019@mail.sustech.edu.cn}

\author[Y. Zhao]{Yulin Zhao\textsuperscript{*}}
\thanks{\textsuperscript{*}Corresponding author: Yulin Zhao (\texttt{mcszyl@mail.sysu.edu.cn}).}
\address{School of Mathematics (Zhuhai), Sun Yat-sen University, Zhuhai 519082, Guangdong, P. R. China}
\email{mcszyl@mail.sysu.edu.cn}

\begin{abstract}
Let $\alpha(n)$ denote the maximum number of distinct real invariant straight lines of a real planar polynomial differential system of degree $n$ having only finitely many such lines. 
The study of $\alpha(n)$ goes back to the \emph{Invariant Straight Line Conjecture} proposed by Yanqian Ye in the 1980s, and the exact values of $\alpha(n)$ were not known for $n\geq6$.
In this paper, we prove that $\alpha(n)\leq 3n-3$ for every $n\geq6$, improving the classical upper bound $3n-1$. 
Together with previously known lower bounds, we obtain $\alpha(6)=15$, $\alpha(7)=18$, $\alpha(9)=24$, and $\alpha(11)=30$. 
The proof uses Panov's classification of real projective line arrangements satisfying the Hirzebruch property (\emph{Geom.\ Topol.}, 2018) and some arguments on the fixed points of certain rational maps.
\end{abstract}

\date{}
\maketitle
\section{Introduction and Main Results}

A planar polynomial differential system determines an algebraic foliation, and its invariant algebraic curves provide a natural link between the algebraic structure of the system and its global dynamics (cf.~\cite{Jouanolou1979,Schlomiuk1993}).
A broader interplay between algebraic geometry and polynomial differential systems is reflected in Hilbert's sixteenth problem.
In the planar setting, its first part concerns the topology of real algebraic curves of a given degree, in particular, the number and relative positions of their connected components (cf.~\cite{Gudkov1974,Viro1986,DegtyarevKharlamov2000}).
The second part concerns the number and relative positions of limit cycles of planar polynomial differential systems of a given degree (cf.~\cite{Ilyashenko2002,JibinLi2003,ChengzhiLi2025}).
Although these two questions concern different geometric and dynamical objects, they share a common theme: \emph{understanding global configurations through the algebraic structure of the defining polynomials}.

In this paper, we study a related problem at the intersection of dynamical systems and algebraic geometry, namely, determining the maximum number of real invariant straight lines of a real planar polynomial differential system of a given degree.
To formulate the problem, consider a real planar polynomial differential system
\begin{equation}
    \label{planar_system}
    \dot{x}=P(x,y), \qquad \dot{y}=Q(x,y),
\end{equation}
where $P,Q\in\mathbb R[x,y]$.
We denote by \(\mathcal X=P(x,y)\,\partial_x+Q(x,y)\,\partial_y\) the associated polynomial vector field, and write $n=\max\{\deg P,\deg Q\}$ for the degree of the system.

Let $f\in\mathbb R[x,y]$ be a nonconstant polynomial.
The algebraic curve $f=0$ is called an \emph{invariant algebraic curve} of system~\eqref{planar_system} if there exists a polynomial $K\in\mathbb R[x,y]$ such that
\[
    \mathcal X(f)=K(x,y)f(x,y).
\]
The polynomial $K$ is called the \emph{cofactor} of $f$.
This identity shows the invariance of the curve under the flow of the system.
In particular, a real affine straight line $\ell=ax+by+c=0$, where $a,b,c\in\mathbb R$ and $(a,b)\ne(0,0)$, is called an \emph{invariant straight line} if
\[
    aP(x,y)+bQ(x,y)=K_\ell(x,y)\ell(x,y)
\]
for some polynomial $K_\ell\in\mathbb R[x,y]$, or equivalently, if $\ell\mid(aP+bQ)$.
Invariant straight lines are the simplest invariant algebraic curves, but their possible number is already governed by substantial algebraic and geometric constraints.
A line consisting entirely of equilibria is also included in our count.

Let $N(P,Q)\in\mathbb Z_{\geq0}\cup\{\infty\}$ denote the number of distinct real invariant straight lines of system~\eqref{planar_system}.
Since some systems may have infinitely many invariant straight lines, we restrict our attention to systems having finitely many such lines.
For each integer $n>1$, define
\begin{equation*}
    \alpha(n)=\sup\left\{ N(P,Q)\;\middle|\; \max\{\deg P,\deg Q\}=n,\quad N(P,Q)<\infty \right\}.
\end{equation*}
Thus, $\alpha(n)$ is the maximum number of distinct real invariant straight lines among all real planar polynomial differential systems of degree $n$ having finitely many invariant straight lines.

In the middle of the 1980s, Yanqian Ye proposed the following conjecture, which became known as the \emph{Invariant Straight Line Conjecture}:

\medskip
\noindent\textbf{Invariant Straight Line Conjecture.}
\begin{equation*}
    \alpha(n)=
    \begin{cases}
        2n+1, & \text{if }n\text{ is even},\\
        2n+2, & \text{if }n\text{ is odd}.
    \end{cases}
\end{equation*}
The conjecture is valid for $n=2,3,4$, for which $\alpha(2)=5$, $\alpha(3)=8$, $\alpha(4)=9$.
An early study of the cubic and quartic cases was given by Zhang~\cite{Zhang1993}, and some arguments were subsequently corrected by Zhang and Ye~\cite{ZhangYe1998}.
For quartic systems, Sokulski~\cite{Sokulski1996} established the sharp upper bound of nine invariant straight lines.
Art\'es, Gr\"unbaum and Llibre~\cite{AGL1998} also provided short proofs of the quadratic and cubic cases.

However, the conjecture fails already for $n=5$.
Art\'es, Gr\"unbaum and Llibre~\cite{AGL1998} proved that $\alpha(5)=14$, exceeding the conjectured value $12$.
Moreover, they constructed counterexamples for every degree $n\in\{6,\ldots,20\}$ and obtained corresponding lower bounds for $\alpha(n)$.
The general upper bound
\[
    \alpha(n)\leq3n-1
\]
is due to \.{Z}o{\l}\k{a}dek, as acknowledged by Art\'es, Gr\"unbaum and Llibre~\cite{AGL1998}, who also provided a proof in Proposition~4 of their paper.
The previously known bounds are summarized in Table~\ref{table}.

\begin{table}[!htbp]
    \centering
    \small
    \setlength{\tabcolsep}{3pt}
    \begin{tabular*}{\textwidth}{@{\extracolsep{\fill}}*{10}{c}@{}}
        \toprule
        $n=$ & $2$ & $3$ & $4$ & $5$ & $6$ & $7$ & $8$ & $9$ & $10$ \\
        $\alpha(n)=$ & $5$ & $8$ & $9$ & $14$ & $[15,17]$ & $[18,20]$ & $[19,23]$ & $[24,26]$ & $[25,29]$ \\
        \midrule
        $11$ & $12$ & $13$ & $14$ & $15$ & $16$ & $17$ & $18$ & $19$ & $20$ \\
        $[30,32]$ & $[31,35]$ & $[32,38]$ & $[33,41]$ & $[36,44]$ & $[37,47]$ & $[38,50]$ & $[39,53]$ & $[42,56]$ & $[43,59]$ \\
        \bottomrule
    \end{tabular*}
    \captionsetup{position=bottom,width=0.85\textwidth,justification=justified,singlelinecheck=false}
    \caption{The notation $\alpha(n)=[n_1,n_2]$ means $n_1\leq\alpha(n)\leq n_2$.}
    \label{table}
\end{table}
For each $n=6,\ldots,20$, the known lower and upper bounds in Table~\ref{table} do not coincide.
Improving the general upper bound is therefore the main objective of the present paper.

We first recall the geometric ideas about the lower bound constructions of Art\'es, Gr\"unbaum and Llibre.
Their constructions are closely related to the geometry of line arrangements in $\mathbb{RP}^2$.
More precisely, they derived several geometric restrictions that must be satisfied by an arrangement of invariant lines of a polynomial differential system of degree $n$, and formulated a corresponding Geometric Straight Line Question.
They then used suitable simplicial arrangements from Gr\"unbaum's catalogue~\cite{Grunbaum1971} to construct counterexamples to the Invariant Straight Line Conjecture.
They also constructed an infinite family of line arrangements that gives negative answers to the associated geometric question for infinitely many degrees.
For selected arrangements, the corresponding vector fields were obtained by solving linear systems for their undetermined coefficients, and further lower bounds were derived through a degree raising construction~\cite{AGL1998}.

On the other hand, obtaining sharper upper bounds is more difficult.
Algebraic and projective geometric methods have provided effective tools for studying invariant curves and line arrangements, but a general improvement of the classical bound $3n-1$ has remained elusive.
An important contribution in this direction is Pereira's extactic curve method~\cite{Pereira2001}, which relates invariant algebraic curves to the inflection loci of projective foliations.
In particular, for a projective foliation of degree $d$, the first extactic curve, whenever nonzero, has degree $3d$ and contains every invariant projective line as a component.
Canaan and Coutinho~\cite{CanaanCoutinho2014} classified the arrangements of ten lines in $\mathbb{RP}^2$ that can occur as invariant line arrangements of real polynomial differential equations of degree four.
These results reveal substantial geometric restrictions on invariant line arrangements, but they do not provide a strict improvement of the general upper bound for arbitrary degree.
This motivates us to investigate additional constraints arising from the local geometry of real projective foliations and from the rational maps induced by their highest homogeneous terms.

Our main result is the following improvement of the classical upper bound.

\begin{theorem}\label{main_result}
If $n\geq6$, then $\alpha(n)\leq3n-3$.
\end{theorem}

Combining Theorem~\ref{main_result} with the lower bounds obtained by Art\'es, Gr\"unbaum and Llibre~\cite{AGL1998} (see also Table~\ref{table}), we obtain the following exact values.

\begin{corollary}\label{corollary}
$\alpha(6)=15$, $\alpha(7)=18$, $\alpha(9)=24$, $\alpha(11)=30$.
\end{corollary}

We outline the proof of Theorem~\ref{main_result}.
Suppose, to the contrary, that a system of degree $n\geq6$ satisfies $3n-2\leq N(P,Q)<\infty$.
The associated projective foliation $\mathcal F$ has degree $n$ and its inflection divisor has the form
\[
    I(\mathcal F)=L_1+\cdots+L_{3n-2}+L_\infty+L,
\]
where $L_1,\ldots,L_{3n-2}$ are distinct real affine invariant lines, and $L_\infty$ is the line at infinity.
(The related terminology will be introduced in Section 2.)
The residual line $L$ is also real, and there are three possibilities.

\smallskip
\noindent\textbf{Case I.} \emph{$L$ is a new invariant line.}
By an observation of Panov~\cite[Section~5]{Panov2018}, each of the $3n$ lines meets the others in exactly $n+1$ distinct points.
His classification of real arrangements~\cite[Theorem~1.1]{Panov2018} then gives $n\in\{1,2,3,5\}$.
This shows that when \(n\geq 6\), this case cannot occur.

\smallskip
\noindent\textbf{Case II.} \emph{$L$ is a repeated invariant line.}
Taking $L$ as the line at infinity, we show that the two components of the vector field have proportional homogeneous parts of degree $n$.
Counting by direction then yields at most $2n-1$ affine invariant lines.

\smallskip
\noindent\textbf{Case III.} \emph{$L$ is not invariant.}
In this case, we show that exactly one invariant line $H$ passes through each tangency point $p$ of $\mathcal F$ with $L$.
With $H$ as the line at infinity, $p$ becomes a fixed point of the induced real rational map, and its multiplier equals the tangency multiplicity $k\geq2$.
We rule this out by combining the constraints imposed by the parallel families of invariant lines with the moment identities for fixed points.

The paper is organized as follows.
Section~2 develops the projective background, including projective foliations, inflection divisors, real line arrangements, and rational maps.
Section~3 relates the singularities and tangencies of the foliation to the fixed points of a rational map and establishes bounds on their multipliers.
Section~4 gives the proof of Theorem~\ref{main_result}.
Finally, Section~5 discusses further questions.

\section{Background}
In this section, we associate with the planar system~\eqref{planar_system} a projective foliation on~$\mathbb{CP}^2$ and introduce its inflection divisor. 
Throughout this section, we work over the complex numbers, while keeping track of the real structure induced by the coefficients of the given system. 
We first describe the projectivization of the system and determine the degree of the associated foliation.
We then introduce the affine and projective inflection polynomials and establish their basic properties, including the relation between invariant lines and the inflection divisor, as well as the multiplicity of the line at infinity in this divisor.
We also recall some basic results on real line arrangements and rational maps that will be used in the proof of the main theorem.
For more details, see \cite{Pereira2001,MarinPereira2013,BedrouniMarin2018,Panov2018}.

Throughout this section, we write
\[
    \omega=Q(x,y)\,dx-P(x,y)\,dy
\]
for the affine differential form associated with system~\eqref{planar_system}.

\subsection{Projective Foliations}
To study invariant straight lines in a unified setting, we work in the projective plane $\mathbb{CP}^2$.
A point of $\mathbb{CP}^2$ is represented by a triple $(X,Y,Z)\in\mathbb C^3\setminus\{0\}$ and denoted by homogeneous coordinates $[X:Y:Z]$. 
Two triples differing by a nonzero complex number represent the same point, that is,
\begin{equation*}
    [X:Y:Z]=[\lambda X:\lambda Y:\lambda Z]\quad \text{for all}\quad \lambda\in\mathbb C\setminus\{0\}.
\end{equation*}
The affine chart $Z\ne0$ is identified with $\mathbb C^2$ by setting $x=X/Z$ and $y=Y/Z$.
The complement of this affine chart is the \emph{line at infinity}
$$
    L_\infty=\{Z=0\}.
$$
The projective closure of the affine straight line $\alpha x+\beta y+\gamma=0$, where $\alpha,\beta,\gamma\in\mathbb R$ and $(\alpha,\beta)\ne(0,0)$, is given by $\alpha X+\beta Y+\gamma Z=0$.
It meets $L_\infty$ at the point $[\beta:-\alpha:0]$.
For a polynomial $R(x,y)=\sum_{i+j\le n}r_{ij}x^iy^j$ of degree at most $n$, its \emph{homogenization} to degree $n$ is
\[
    \widehat R(X,Y,Z)=Z^nR(X/Z,Y/Z)=\sum_{i+j\le n}r_{ij}X^iY^jZ^{n-i-j}.
\]
In particular, $\widehat R(X,Y,0)=R_n(X,Y)$, where $R_n$ is the homogeneous part of degree $n$.

\begin{definition}[Projective foliation]
A projective foliation $\mathcal F$ of \emph{projective degree} $d$ on $\mathbb{CP}^2$ is represented by a nonzero homogeneous differential form
\[
    \Omega=a\,dX+b\,dY+c\,dZ,
\]
where $a,b,c\in\mathbb C[X,Y,Z]$ are homogeneous polynomials of degree $d+1$ with no common nonconstant factor and satisfy the Euler condition
\[
    Xa+Yb+Zc=0.
\]
The singular points of $\mathcal F$ are the common zeros of $a,b,c$ in $\mathbb{CP}^2$.
\end{definition}
Since the original system has real coefficients, its associated projective foliation is defined over $\mathbb R$.

A projective line $\ell=0$, where $\ell$ is a homogeneous linear polynomial, is invariant if the foliation is tangent to it at every regular point.
Equivalently, $\ell$ divides every coefficient of the exterior product $\Omega\wedge d\ell$.
In particular, $L_\infty$ is invariant if and only if $Z\mid a$ and $Z\mid b$.

Let $\widehat P$ and $\widehat Q$ be the homogenizations of $P$ and $Q$ to degree $n$.
Consider the homogeneous differential form
\begin{equation}
    \label{oneform}
    \Omega_0 =Z\widehat Q\,dX-Z\widehat P\,dY +(Y\widehat P-X\widehat Q)\,dZ.
\end{equation}
It satisfies the Euler condition, and its restriction to the chart $Z=1$ is precisely $\omega$.
The projective foliation associated with system~\eqref{planar_system} is defined by the saturated form obtained from $\Omega_0$ by dividing out the greatest common homogeneous factor of its coefficients.
The saturated form defines the standard projective extension of the foliation determined by $\omega$, see \cite[Section~3]{LlibreSchlomiuk2004}.

A homogeneous planar vector field $P_j\partial_x+Q_j\partial_y$ of degree $j\geq1$ is called \emph{radial} if
\[
    xQ_j-yP_j\equiv0.
\]
Equivalently, \((P_j,Q_j)=h(x,y)(x,y)\) for some homogeneous polynomial $h$ of degree $j-1$.

The following proposition describes the degree of the projective foliation in terms of the highest homogeneous part of the affine vector field, see also \cite[Section~2.4]{CousinMendesPan2019}.

\begin{proposition}\label{degree_and_infinity}
Suppose that $P$ and $Q$ are coprime in $\mathbb C[x,y]$, and let \( n=\max\{\deg P,\deg Q\}\).
Denote by $P_n,Q_n$ their homogeneous parts of degree $n$.
The projective degree $d$ of the foliation $\mathcal F$ associated with $\mathcal X=P\partial_x+Q\partial_y$ is
\[
    d=
    \begin{cases}
        n, & XQ_n-YP_n\not\equiv0,\\[2mm]
        n-1, & XQ_n-YP_n\equiv0.
    \end{cases}
\]
Moreover, $L_\infty$ is invariant if and only if $d=n$.
\end{proposition}

\begin{proof}
Any common irreducible factor of $\widehat P$ and $\widehat Q$ is homogeneous and must be a scalar multiple of $Z$, since otherwise setting $Z=1$ would give a nonconstant common factor of $P$ and $Q$.
Since at least one of $P$ and $Q$ has degree $n$, their homogenizations cannot both be divisible by $Z$.
Thus, \( \gcd(\widehat P,\widehat Q)=1\) and \(\gcd(Z\widehat Q,-Z\widehat P)=Z\).
The coefficient of $dZ$ in \eqref{oneform} satisfies
\[
    \left.(Y\widehat P-X\widehat Q)\right|_{Z=0}=YP_n-XQ_n.
\]

If $XQ_n-YP_n\not\equiv0$, this coefficient is not divisible by $Z$.
Hence $\Omega_0$ is already saturated and its coefficients have degree $n+1$, so $d=n$.
Since the coefficients of $dX$ and $dY$ are both divisible by $Z$, $L_\infty$ is invariant.

If $XQ_n-YP_n\equiv0$, the three coefficients of $\Omega_0$ have greatest common divisor $Z$.
The saturated form $\Omega_0/Z$ has coefficients of degree $n$, so $d=n-1$.
Its first two coefficients, $\widehat Q$ and $-\widehat P$, are coprime and hence cannot both be divisible by $Z$.
Thus $L_\infty$ is not invariant.
\end{proof}

Thus, for $P$ and $Q$ coprime in $\mathbb C[x,y]$, the projective degree $d$ may be one less than the affine degree $n$.
This occurs precisely when the highest homogeneous part of the affine vector field is radial.

\subsection{Inflection Divisors}
We define the \emph{affine inflection polynomial} by
\begin{equation}
    \label{affine_inflection_polynomial}
    \begin{aligned}
        E(x,y) =\det
        \begin{pmatrix}
            P&Q\\
            \mathcal X(P)&\mathcal X(Q)
        \end{pmatrix}
        =P^2Q_x+PQ(Q_y-P_x)-Q^2P_y.
    \end{aligned}
\end{equation}
Along a regular trajectory, \(E\) is the numerator of its signed curvature.

The following lemma relates the affine inflection polynomial to invariant straight lines.

\begin{lemma}\label{lem1}
\textup{([\citen{AGL1998,ChristopherLlibrePereira2007}])}
Every affine invariant line $\ell=0$ satisfies $\ell\mid E$. 
The vector field $\mathcal X$ has finitely many invariant lines if and only if $E\not\equiv0$. 
In this case, $N(P,Q)\leq\deg E\leq3n-1$.
\end{lemma}
Lemma~\ref{lem1} therefore gives the classical upper bound $\alpha(n)\leq3n-1$, see~\cite[Proposition~4]{AGL1998}.
We next extend the definition of the inflection polynomial from the affine setting to the projective setting.
Let
$$
    \Omega=a\,dX+b\,dY+c\,dZ
$$
be the homogeneous differential form defining $\mathcal F$. 
A homogeneous vector field
$$
    \mathcal V=A\partial_X+B\partial_Y+C\partial_Z
$$
of degree $d$ is called a \emph{compatible lift} of $\mathcal F$ if
\[
    (a,b,c)=(A,B,C)\times(X,Y,Z).
\]
Such lifts exist by the Euler condition and differ by a homogeneous multiple of the radial field $\mathcal R=X\partial_X+Y\partial_Y+Z\partial_Z$, see~\cite[Section~2]{Pereira2001}.

\begin{definition}
For a compatible lift $\mathcal V$, the \emph{projective inflection polynomial} is
\begin{equation}
    \label{projective_inflection_polynomial}
    \Delta(X,Y,Z)= \det
    \begin{pmatrix}
        X & Y & Z\\
        A & B & C\\
        \mathcal V(A) & \mathcal V(B) & \mathcal V(C)
    \end{pmatrix}.
\end{equation}
If $\Delta\not\equiv0$, it is homogeneous of degree $3d$ and defines the \emph{inflection divisor}
\[
    I(\mathcal F)=\operatorname{div}(\Delta).
\]
The multiplicity of an irreducible component is its exponent in the factorization of $\Delta$ over $\mathbb C$.
The divisor is called reduced if all its components have multiplicity one.
\end{definition}

The determinant in \eqref{projective_inflection_polynomial} is the first extactic determinant in \cite{Pereira2001}.
For $d\geq1$, the nonzero entries in the three rows of \eqref{projective_inflection_polynomial} are homogeneous of degrees $1$, $d$, and $2d-1$, respectively.
If $d=0$, the coefficients of $\mathcal V$ are constant, so the third row vanishes and $\Delta\equiv0$.

Replacing $\mathcal V$ by $\mathcal V+h\mathcal R$ adds a multiple of the first row to the second and a linear combination of the original first two rows to the third.
Hence $\Delta$ is unchanged.
Rescaling $\Omega$ by a nonzero constant rescales $\Delta$ by a nonzero constant.
Likewise, changing the homogeneous coordinate basis multiplies $\Delta$ by a nonzero constant after the corresponding change of variables.
Consequently, if $\Delta\not\equiv0$, the divisor $I(\mathcal F)$ and its component multiplicities are independent of the choices of $\Omega$, compatible lift, and homogeneous coordinates.

Every invariant projective line $\ell=0$ divides $\Delta$.
Indeed, invariance implies that $\ell\mid\mathcal V(\ell)$ and hence $\ell\mid\mathcal V^2(\ell)$.
Taking $\ell$ as one of the basis linear forms in the determinant gives the divisibility assertion, see~\cite[Proposition~1]{Pereira2001}.
It follows that, if $\Delta\not\equiv0$, every invariant projective line is a component of $I(\mathcal F)$.
In particular, there are at most $3d$ distinct invariant projective lines.

We now relate the projective inflection polynomial to its affine counterpart.
In the chart $Z=1$, the vector field induced by $\mathcal V$ is
\[
    \mathcal X_\Omega =P_\Omega(x,y)\partial_x+Q_\Omega(x,y)\partial_y,
\]
where \( P_\Omega=(A-xC)|_{Z=1}\) and \( Q_\Omega=(B-yC)|_{Z=1}. \)
Let $E_\Omega$ denote the affine inflection polynomial of $\mathcal X_\Omega$.
A direct computation gives
\[
    \Delta(x,y,1)=E_\Omega(x,y).
\]
By homogeneity, we obtain
\begin{equation}
    \label{affine_projective_inflection}
    \Delta(X,Y,Z) =Z^{3d}E_\Omega(X/Z,Y/Z), \qquad Z\ne0.
\end{equation}
If $\Delta\not\equiv0$, the degree of $E_\Omega$ determines the lowest power of $Z$ in \eqref{affine_projective_inflection}.
Therefore,
\[
    \operatorname{mult}_{L_\infty}I(\mathcal F) =3d-\deg E_\Omega.
\]
In particular, when $P,Q$ are coprime and $d=n$, the form $\Omega_0$ in~\eqref{oneform} is already saturated.
We may choose the compatible lift
\[
    \mathcal V=\widehat P\partial_X+\widehat Q\partial_Y.
\]
Consequently, $E_\Omega=E$, and we obtain
\begin{equation}
    \label{infinity_inflection_multiplicity}
    \operatorname{mult}_{L_\infty} I(\mathcal F)=3n-\deg E.
\end{equation}
Thus, the multiplicity of the line at infinity records the difference between the degree of the projective inflection divisor and that of its affine restriction.

\subsection{Line Arrangements in $\mathbb{CP}^2$}
Following Hirzebruch~\cite[Section~1]{Hirzebruch1983}, we recall the following definition.

\begin{definition}
A \emph{line arrangement} in $\mathbb{CP}^2$ is a finite collection of distinct projective lines
\[
    \mathcal A=\{L_1,\ldots,L_m\}.
\]
It is called \emph{real} if each $L_i$ can be defined by a homogeneous linear equation with real coefficients.
\end{definition}

Following Panov and Petrunin~\cite[Section~1.4]{PanovPetrunin2016}, we introduce the following property.

\begin{definition}[Hirzebruch property]
A line arrangement $\mathcal A$ in $\mathbb{CP}^2$ is said to satisfy the Hirzebruch property if it consists of $3r$ lines for some positive integer $r$, and each line of $\mathcal A$ intersects the other lines in exactly $r+1$ distinct points.
\end{definition}

The following result is a consequence of Panov's classification~\cite[Theorem~1.1]{Panov2018}.
\begin{proposition}
\label{prop:panov-real-arrangements}
If a real line arrangement in $\mathbb{CP}^2$ satisfies the Hirzebruch property and consists of $3r$ lines, then \( r\in\{1,2,3,5\}. \)
\end{proposition}
Indeed, since every line of the arrangement is defined over $\mathbb R$, its real locus is a projective line in $\mathbb{RP}^2$, and the given arrangement is the complexification of the corresponding arrangement in $\mathbb{RP}^2$.
The incidence relations are preserved under this correspondence.
Panov \cite{Panov2018} classifies precisely these real arrangements and identifies four possibilities, consisting of $3$, $6$, $9$, and $15$ lines, respectively.
This gives the asserted values of $r$.

\subsection{Rational Maps}

Throughout this subsection, let $g:\mathbb{CP}^1\to\mathbb{CP}^1$ be a nonconstant rational map of algebraic degree $d$.

\begin{definition}[Local degree and critical multiplicity]
For $a\in\mathbb{CP}^1$, choose local holomorphic coordinates $z$ at $a$ and $w$ at $g(a)$, with $z(a)=w(g(a))=0$.
The local degree of $g$ at $a$, denoted by $\deg_a g$, is the unique integer $e\geq1$ such that
\[
    (w\circ g\circ z^{-1})(t) =ct^e+O(t^{e+1}),\qquad c\ne0.
\]
The {critical multiplicity} of $a$ is $\deg_a g-1$, which is also called the ramification order.
Equivalently, it is the order of vanishing of the derivative of the local expression of $g$.
The point $a$ is called {critical} if $\deg_a g\geq2$ and {noncritical} if $\deg_a g=1$.
\end{definition}

\begin{definition}[Fixed point and multiplier]
A point $a\in\mathbb{CP}^1$ is a {fixed point} of $g$ if $g(a)=a$.
Choose a local coordinate $z$ centered at $a$ and use the same coordinate on the source and target.
Writing \(\widetilde g=z\circ g\circ z^{-1}\), the {multiplier} of $g$ at $a$, denoted by $g'(a)$, is defined as $\widetilde g'(0)$.
A fixed point is critical if and only if its multiplier is zero.
\end{definition}

We write
\(
    \operatorname{Fix}(g)=\{a\in\mathbb{CP}^1:g(a)=a\}.
\)
At a finite fixed point, the multiplier is the usual complex derivative.
If $\infty$ is fixed, using the standard affine coordinate $z$ and the local coordinate $t=1/z$ at infinity, the local expression is
$$
    \widetilde g(t)=\frac{1}{g(1/t)}.
$$
Consequently, $g'(\infty)=\widetilde g'(0)$ and $\deg_\infty g=\operatorname{ord}_0\widetilde g$.
Local degrees and critical multiplicities are independent of the choice of local coordinates, as are multipliers at fixed points.
In particular, these quantities are preserved under M\"obius conjugacy.

\begin{definition}[Multiplicity of a fixed point]
\label{def:fixed-point-multiplicity}
Suppose that $g$ is not the identity.
The {multiplicity} of a fixed point $a$ is the order of vanishing of $\widetilde g(t)-t$ at $t=0$, where $\widetilde g$ is the local expression of $g$ in a coordinate centered at $a$, with the same coordinate used on the source and target.
The fixed point is called {simple} if its multiplicity is one, or equivalently, if $g'(a)\ne1$.
\end{definition}

The multiplicity of a fixed point $a$ need not equal the local degree of $g$ at $a$.
For example, at a critical fixed point the local degree is at least two, but the point is simple because its multiplier is zero.
Like the local degree, the multiplicity of a fixed point is invariant under M\"obius conjugacy.

With definitions and notation above, we recall some basic results.
We begin with Riemann-Hurwitz formula~\cite[Theorem~4.16]{Miranda1995}.
\begin{theorem}[Riemann-Hurwitz formula]
Let $f:C\to D$ be a nonconstant holomorphic map of degree $d$ between compact connected Riemann surfaces of genera $g_C$ and $g_D$.
Then
\[
    2g_C-2=d(2g_D-2) +\sum_{a\in C}(\deg_a f-1),
\]
where $\deg_a f$ denotes the local degree of $f$ at $a$, defined in the same way as above.
In particular, for a rational map of degree $d$ on $\mathbb{CP}^1$, we have
\begin{equation}
    \label{eq:riemann-hurwitz}
    \sum_{a\in\mathbb{CP}^1}(\deg_a g-1)=2d-2.
\end{equation}
Thus the sum of the critical multiplicities over all points of $\mathbb{CP}^1$, including infinity if it is critical, is exactly $2d-2$.
\end{theorem}

For fixed points of rational maps on $\mathbb{CP}^1$, we have the following results.

\begin{lemma}[ {\cite[Lemma~12.1]{Milnor2006}}]
\label{lem:fixed-point-count}
A rational map $g$ of degree $d\geq1$ that is not the identity has exactly $d+1$ fixed points on $\mathbb{CP}^1$, counted with multiplicity.
In particular, if $g$ has $d+1$ distinct fixed points, then all of them are simple in the sense of Definition~\ref{def:fixed-point-multiplicity}.
\end{lemma}

\begin{theorem}[{\cite[Lemmas~12.2--12.3 and Theorem~12.4]{Milnor2006}}]
\label{thm:holomorphic-fixed-point}
Let $g$ be a rational map on $\mathbb{CP}^1$ that is not the identity.
For each fixed point $a$, we define the \emph{holomorphic index} of $g$ at $a$, also called the \emph{residue fixed point index}, by
\[
    \iota(g,a)=\operatorname{Res}_{t=0} \frac{dt}{t-\widetilde g(t)},
\]
where $\widetilde g$ is the local expression of $g$ in a coordinate centered at $a$.
This index is independent of the choice of local coordinate and satisfies
\[
    \sum_{g(a)=a}\iota(g,a)=1.
\]
At a simple fixed point, \(\iota(g,a)={1}/{(1-g'(a))}\).
Consequently, if all fixed points are simple, then
\begin{equation}
    \label{eq:holomorphic-fixed-point}
    \sum_{g(a)=a}\frac{1}{1-g'(a)}=1.
\end{equation}
\end{theorem}

The following proposition gives a formula for  rational maps with critical fixed points of high local degree, which is a generalization of formula (\ref{eq:holomorphic-fixed-point}).
Related moment identities for polynomial maps occur in \cite[Section~5]{Sugiyama2023}.
For rational maps, the zeroth moment recovers \eqref{eq:holomorphic-fixed-point}, and the local degree at the chosen critical fixed point determines how many further moments vanish.

\begin{proposition}
\label{prop:fixed-point-moments}
Let $g$ be a rational map on $\mathbb{CP}^1$ all of whose fixed points are simple.
Let $c$ be any critical fixed point of local degree $e=\deg_c g\geq2$, and let $\phi_c$ be any M\"obius transformation satisfying $\phi_c(c)=\infty$.
Then
\begin{equation*}
    \sum_{p\in\operatorname{Fix}(g)\setminus\{c\}} \frac{\phi_c(p)^j}{1-g'(p)}=0, \qquad 0\leq j\leq e-2.
\end{equation*}
Here $g'(p)$ denotes the multiplier, including when $p=\infty$, and we adopt the convention $\phi_c(p)^0=1$ for every $p\ne c$.
Moreover,
\begin{equation*}
    \sum_{p\in\operatorname{Fix}(g)\setminus\{c\}} \frac{\phi_c(p)^{e-1}}{1-g'(p)}\ne0.
\end{equation*}
\end{proposition}

\begin{proof}
Set \( \widehat g=\phi_c\circ g\circ\phi_c^{-1}\).
Its finite fixed points are precisely the points $\phi_c(p)$ with $p\in\operatorname{Fix}(g)\setminus\{c\}$, and their multipliers agree with those of $g$.
Moreover, $\infty$ is a fixed point of $\widehat g$ of local degree $e$.

In the local coordinate $t=1/w$ at infinity, the local expression of $\widehat g$ has the form
\[
    \widetilde g(t)=at^e+O(t^{e+1}),\qquad a\ne0.
\]
Consequently, for some $A\ne0$,
\(
    \widehat g(w)=Aw^e+O(w^{e-1})
\)
as $w\to\infty$, and hence
\[
    \frac{1}{w-\widehat g(w)} =-\frac{1}{Aw^e}+O(w^{-e-1}).
\]

Since all fixed points are simple, the rational function \(1/(w-\widehat g(w))\) has simple finite poles precisely at the finite fixed points of $\widehat g$.
The residue at a finite fixed point $\phi_c(p)$ is \({1}/(1-g'(p))\). 
At a finite pole of $\widehat g$, the above rational function extends holomorphically with value zero.
Moreover, its decay at infinity implies that its partial fraction expansion has no polynomial part.
Therefore, 
\begin{align*}
    \frac{1}{w-\widehat g(w)}=\sum_{p\in\operatorname{Fix}(g)\setminus\{c\}} \frac{1}{1-g'(p)} \frac{1}{w-\phi_c(p)}=\sum_{j\geq0}\frac{1}{w^{j+1}} \sum_{p\in\operatorname{Fix}(g)\setminus\{c\}} \frac{\phi_c(p)^j}{1-g'(p)}.
\end{align*}
Comparing the coefficients of $w^{-1},\ldots,w^{-e}$ with the expansion at infinity gives
\[
    \sum_{p\in\operatorname{Fix}(g)\setminus\{c\}} \frac{\phi_c(p)^j}{1-g'(p)}=0, \qquad 0\leq j\leq e-2,
\]
while the coefficient corresponding to $j=e-1$ is $-1/A\ne0$.

This completes the proof.
\end{proof}

\section{Preliminaries}
We first study the order of vanishing of the affine inflection polynomial at a singular point.
We then take a real invariant line as the line at infinity and relate the singularities on this line to the fixed points of a rational map.
In Proposition~\ref{prop:tangency-eigenvalues}, we show that the multiplicity of each tangency with the residual line equals the multiplier of the corresponding fixed point.
Finally, we derive bounds that rule out integer multipliers greater than one for certain real rational maps.

\subsection{Local Properties of Singular Points}

Let $p\in\mathbb{CP}^2$ be a singular point of $\mathcal F$.
By choosing a suitable affine chart and translating coordinates, we may assume that $p$ is the origin.
Let $\mathcal X=P\partial_x+Q\partial_y$ be a saturated affine representative of $\mathcal F$ in this chart, so that $P(0,0)=Q(0,0)=0$.
Set
\begin{equation}
    \label{local_homogeneous_expansion}
    F=(P,Q)^{\mathsf T} =F_r+F_{r+1}+\cdots,\qquad F_r\not\equiv0,\qquad r\geq1,
\end{equation}
where $F_j=(P_j,Q_j)^{\mathsf T}$ is homogeneous of degree $j$.
In this chart, we denote the affine inflection polynomial $E_\Omega$ of Section~2 by $E$.
By \eqref{affine_inflection_polynomial},
\begin{equation}
    \label{local_inflection}
    E=\det(F,DF\cdot F).
\end{equation}
When $\Delta\not\equiv0$, this polynomial gives a local equation for $I(\mathcal F)$.
More precisely, it differs from a local defining equation of the divisor only by a nonvanishing factor.

\begin{definition}
A singular point $p$ is called \emph{nondegenerate} if \(\det DF(p)\ne0\).
This condition is independent of the choice of local coordinates and of the local vector field representing the foliation.
\end{definition}

For a polynomial $H$ with scalar or vector values, we write $\operatorname{ord}_0 H$ for its order of vanishing at the origin, that is, the least degree of a nonzero homogeneous term of $H$.
We set $\operatorname{ord}_0 0=+\infty$.

In the proof of Lemma~4.1, Mar\'in and Pereira~\cite{MarinPereira2013} derive the local order estimates below and bound the number of invariant lines through a singular point.
We include the argument in the form needed here.

\begin{lemma}\label{lem_local_order}
Let the origin be a singular point of $\mathcal X$, and let $r$ be defined by \eqref{local_homogeneous_expansion}.
Then
\begin{equation*}
    \operatorname{ord}_0E\geq3r-1.
\end{equation*}
If $F_r$ is radial and $F_j$, with $j>r$, is the first nonradial homogeneous term, then
\begin{equation*}
    \operatorname{ord}_0E\geq2r+j-1.
\end{equation*}
Moreover, if $F_j$ is the first nonradial homogeneous term of $\mathcal X$, then at most $j+1$ distinct invariant complex straight lines can pass through the origin.
\end{lemma}

\begin{proof}
Since $P$ and $Q$ vanish to order at least $r$, their first derivatives vanish to order at least $r-1$.
It follows from \eqref{local_inflection} that $ \operatorname{ord}_0E\geq2r+(r-1)=3r-1$.

Suppose next that $F_r$ is radial and that $F_j$, with $j>r$, is the first nonradial homogeneous term.
Writing $z=(x,y)^{\mathsf T}$, we may decompose
\[
    F=h(x,y)z+G(x,y),
\]
where $hz=\sum_{i=r}^{j-1}F_i$.
Thus $\operatorname{ord}_0 h=r-1$, and $F_j$ is the first nonzero homogeneous term of $G$.
We have
\[
    DF\cdot F =hF+(\nabla h\cdot F)z+DG\cdot F.
\]
Since $\det(F,hF)=0$ and $\det(F,z)=\det(G,z)$, equation~\eqref{local_inflection} gives
\[
    E=(\nabla h\cdot F)\det(G,z)+\det(F,DG\cdot F).
\]
The first term has order at least $(2r-2)+(j+1)$, and the second has order at least $r+(j-1)+r$.
Thus
\[
    \operatorname{ord}_0E\geq2r+j-1.
\]
In fact, equality holds.
Let $h_{r-1}$ be the homogeneous part of $h$ of degree $r-1$.
Using Euler's identities $\nabla h_{r-1}\cdot z=(r-1)h_{r-1}$ and $DF_j\cdot z=jF_j$ in the two terms above, we obtain
\[
    E_{2r+j-1} =(j-r+1)h_{r-1}^{\,2}\det(z,F_j)\not\equiv0,
\]
since $F_j$ is nonradial.

Finally, suppose that the line through the origin with direction $[u:v]\in\mathbb{CP}^1$ is invariant.
Its invariance implies
\[
    uQ(tu,tv)-vP(tu,tv)\equiv0.
\]
Since all homogeneous terms of degree less than $j$ are radial, comparison of the terms of degree $j$ yields
\[
    uQ_j(u,v)-vP_j(u,v)=0.
\]
As $F_j$ is nonradial, the expression on the left is a nonzero homogeneous polynomial of degree $j+1$ in $(u,v)$.
It therefore has at most $j+1$ distinct zeros in $\mathbb{CP}^1$, proving the assertion.
\end{proof}

For reduced convex foliations, whose inflection divisors consist of distinct invariant lines, nondegeneracy of the singularities is known from \cite[Lemma~6.8]{BedrouniMarin2018}.
We use Lemma~\ref{lem_local_order} to show that when the inflection divisor is reduced and consists of real projective lines, all singularities are real and nondegenerate even if one of the lines is not invariant.

\begin{proposition}
\label{prop_nondegenerate_singularities}
Suppose that the inflection divisor $I(\mathcal F)$ is reduced and consists of distinct real projective lines, at most one of which fails to be invariant.
Then every singular point of $\mathcal F$ is real and nondegenerate.
\end{proposition}

\begin{proof}
Let $p$ be a complex singular point, and choose a suitable affine chart with local coordinates centered at $p$.
By Lemma~\ref{lem_local_order},
\[
    \operatorname{ord}_p I(\mathcal F) =\operatorname{ord}_0E\geq3r-1\geq2.
\]
Since $I(\mathcal F)$ is reduced and consists of distinct real projective lines, at least two of its components pass through $p$.
The intersection of two distinct real projective lines is a real point.
Hence $p\in\mathbb{RP}^2$.

We may therefore choose real local affine coordinates with $p=(0,0)$.
Let $m$ be the number of distinct invariant lines passing through $p$.
Since at most one component of the inflection divisor fails to be invariant, we have
\(
\operatorname{ord}_0E\leq m+1.
\)

We first show that the linear part of $\mathcal X$ does not vanish.
Suppose that the first nonzero homogeneous term has degree $r$.
If $F_r$ is nonradial, Lemma~\ref{lem_local_order} gives $m\leq r+1$.
Consequently,
\[
    3r-1\leq\operatorname{ord}_0E \leq m+1\leq r+2,
\]
which implies $r=1$.
If $F_r$ is radial, let $F_j$, with $j>r$, be the first nonradial homogeneous term.
Such a term must exist, since otherwise $F=h(x,y)(x,y)^{\mathsf T}$ and $E\equiv0$, contrary to $\Delta\not\equiv0$.
By Lemma~\ref{lem_local_order}, we have $m\leq j+1$, and hence
\[
    2r+j-1\leq\operatorname{ord}_0E \leq m+1\leq j+2.
\]
Again, this implies $r=1$.
Therefore the linear part of $\mathcal X$ is nonzero.

Write
\[
    F(z)=Az+O(\|z\|^2), \qquad A=DF(0).
\]
The quadratic homogeneous part of the inflection polynomial is
\begin{equation}
    \label{eq_quadratic_inflection}
    E_2(z)=\det(Az,A^2z)=\det(A)\det(z,Az).
\end{equation}
We claim that $\det A\ne0$.
Suppose, to the contrary, that $\det A=0$.

If $A$ is nilpotent, then $A^2=0$, so $E_2\equiv0$ and $\operatorname{ord}_0E\geq3$.
Since $A\ne0$, it has exactly one real eigendirection.
As the direction of every invariant line through the origin must be an eigendirection of $A$, we have $m\leq1$.
It follows that
\[
    3\leq\operatorname{ord}_0E \leq m+1\leq2,
\]
a contradiction.

It remains to consider the case in which $A$ has eigenvalues $\lambda\ne0$ and $0$.
These eigenvalues are distinct, so we may choose real linear coordinates in which
\[
    A=
    \begin{pmatrix}
        \lambda&0\\
        0&0
    \end{pmatrix}.
\]
Again, $E_2\equiv0$, and therefore $\operatorname{ord}_0E\geq3$.
Every invariant line through the origin must have one of the two eigendirections of $A$.
Thus $m\leq2$, and
\[
    3\leq\operatorname{ord}_0E \leq m+1\leq3.
\]
Consequently, exactly three components of $I(\mathcal F)$ pass through the origin, and exactly two of them are invariant.
We may take the two invariant lines as the coordinate axes.
Their invariance implies that
\[
    \begin{aligned}
        P(x,y)&=x\bigl(\lambda+a_{10}x+a_{01}y+\cdots\bigr),\\
        Q(x,y)&=y\bigl(b_{10}x+b_{01}y+\cdots\bigr).
    \end{aligned}
\]
Substituting these expressions into \eqref{local_inflection}, we find that the cubic homogeneous part of $E$ is \( E_3(x,y)=-\lambda^2b_{01}xy^2 \).
If $b_{01}=0$, then $E_3\equiv0$, and hence $\operatorname{ord}_0E\geq4$.
This contradicts $\operatorname{ord}_0E=3$.
If $b_{01}\ne0$, then $E_3$ contains the repeated linear factor $y^2$.
On the other hand, since exactly three distinct components of the reduced inflection divisor pass through the origin, its cubic homogeneous part must be the product of three pairwise nonproportional linear forms, up to a nonzero constant.
This is again a contradiction.

We conclude that $\det A\ne0$, and therefore every singular point of $\mathcal F$ is nondegenerate.
\end{proof}

\subsection{Affine Charts at Infinity}
\label{subsec:invariant-charts}

An intersection of two distinct invariant lines is a singularity of the foliation.
Indeed, at a regular point the foliation determines a unique tangent direction, whereas two distinct projective lines passing through the same point have different tangent directions.

Let $H$ be a real invariant line of a foliation $\mathcal F$ of degree $d$, and choose real homogeneous coordinates with $H=\{Z=0\}$.
Write
\[
    \Omega=a\,dX+b\,dY+c\,dZ
\]
for its saturated homogeneous differential form.
By invariance and the Euler condition, we may write
\[
    a=ZB,\qquad b=-ZA,\qquad c=YA-XB,
\]
where $A,B$ are homogeneous polynomials of degree $d$.
Thus
\[
    \mathcal V=A\partial_X+B\partial_Y
\]
is a compatible lift of $\Omega$.

The induced affine system in the chart $Z=1$ is 
\begin{equation*}
    P(x,y)=A(x,y,1),\qquad Q(x,y)=B(x,y,1).
\end{equation*}
The polynomials $A$ and $B$ are coprime, since a common nonconstant factor would divide all coefficients of $\Omega$.
Consequently, the induced affine pair $P,Q$ is also coprime.
Moreover, its degree is exactly $d$: otherwise $Z$ would divide both $A$ and $B$, again contrary to the saturation of $\Omega$.

Denote the highest homogeneous parts of $P,Q$ by $P_d,Q_d$, respectively.
They are given by
\[
    P_d(X,Y)=A(X,Y,0),\qquad Q_d(X,Y)=B(X,Y,0).
\]
Furthermore,
\(
    XQ_d-YP_d\not\equiv0,
\)
since otherwise $Z$ would divide $YA-XB$ and hence all coefficients of $\Omega$.

In the chart $X=1$, with coordinates $t=Y/X$ and $v=Z/X$, the induced local system is
\begin{equation}
    \label{eq:local-field-at-infinity}
    \dot t=B(1,t,v)-tA(1,t,v),\qquad \dot v=-vA(1,t,v).
\end{equation}
At a singular point $[1:t_0:0]$ on $H$, the normal quotient has dimension one. The eigenvalues along $H$ and on this quotient are, respectively,
\begin{equation}
    \label{eq:infinity-eigenvalues}
    \left. \frac{d}{dt}\bigl(Q_d(1,t)-tP_d(1,t)\bigr) \right|_{t=t_0}, \qquad -P_d(1,t_0).
\end{equation}

Set
\[
    W_H(X,Y)=XQ_d(X,Y)-YP_d(X,Y).
\]
The polynomial $W_H$ is homogeneous of degree $d+1$ and is not identically zero.
It follows from \eqref{eq:local-field-at-infinity}, together with the analogous expression in the chart $Y=1$, that the singular points on $H$ are precisely the zeros of $W_H$ in $\mathbb{CP}^1$.
When all singularities on $H$ are nondegenerate, Bedrouni and Mar\'in~\cite[Proposition~6.4]{BedrouniMarin2018} use the highest homogeneous part of the defining affine $1$-form to construct a homogeneous foliation of the same degree.
They apply this construction to reduced convex foliations in~\cite[Proposition~3.2]{BedrouniMarin2020}.

Suppose now that all complex singularities of $\mathcal F$ are nondegenerate.
Then $P_d,Q_d$ have no common projective zero.
Indeed, such a common zero would give a singular point on $H$ with zero normal eigenvalue, contradicting nondegeneracy.
Hence
\[
    g:\mathbb{CP}^1\longrightarrow\mathbb{CP}^1, \qquad [X:Y]\longmapsto[P_d(X,Y):Q_d(X,Y)]
\]
is a rational map of degree $d$, and its fixed points are precisely the singularities of $\mathcal F$ on $H$.

Moreover, all these fixed points are simple.
To see the relation between their multipliers and the eigenvalues, consider a fixed point $t_0$ in the chart $X=1$, where
\[
    g(t)=\frac{Q_d(1,t)}{P_d(1,t)}.
\]
Writing $\lambda_H$ and $\lambda_\perp$ for the two eigenvalues in \eqref{eq:infinity-eigenvalues}, a direct calculation gives
\begin{equation}
    \label{eq:multiplier-eigenvalue}
    g'(t_0)=1-\frac{\lambda_H}{\lambda_\perp}.
\end{equation}
The other chart is analogous.
In particular, under the hypotheses of Proposition~\ref{prop_nondegenerate_singularities}, all fixed points of $g$ are real and simple.

\subsection{Tangencies of the Residual Line}

Throughout this subsection, assume that $\mathcal F$ is a projective foliation of degree $n$ defined over $\mathbb R$ and that its inflection divisor $I(\mathcal F)$ is reduced and consists of real projective lines.
Assume further that $L$ is the only component of $I(\mathcal F)$ that is not invariant.

After a real projective change of coordinates, we may assume that $L=\{Y=0\}$.
The saturated differential form $\Omega$ of $\mathcal F$ then satisfies
\[
    \Omega|_L=T_L(X,Z)(Z\,dX-X\,dZ),
\]
where $T_L$ is a nonzero homogeneous polynomial of degree $n$.
The Euler condition gives this representation, and $T_L\not\equiv0$ because $L$ is not invariant.

The zeros of $T_L$, counted over $\mathbb C$ with multiplicity, are precisely the tangencies of the foliation with $L$, including the singular points on $L$.
In particular, a tangency exists.
Locally, choose affine coordinates with $L=\{y=0\}$ and write
\[
    p_0(x)=P(x,0),\qquad q(x)=Q(x,0).
\]
The local coefficient $q(x)$ differs from the restriction of $T_L$ only by a nonvanishing factor, so the tangency multiplicity is the order of vanishing of $q$.

Since $L$ is a component of $I(\mathcal F)$, we have
\begin{equation}
    \label{eq:tangency-identity}
    p_0^2q' +p_0q(Q_y-P_x)|_{y=0} -q^2P_y|_{y=0}=0.
\end{equation}

\begin{proposition}
\label{prop:tangency-eigenvalues}
Every tangency of $\mathcal F$ with $L$ is a real nondegenerate singularity.
At such a point $p$, let $k$ be its tangency multiplicity.
Then $k\geq2$, and exactly one invariant line component of $I(\mathcal F)$ passes through $p$.
Denote this component by $H$.
The directions of $L$ and $H$ are eigendirections with respective eigenvalues $\lambda,\mu$ satisfying
\begin{equation}
    \label{eq:integer-eigenvalue}
    \mu=-(k-1)\lambda.
\end{equation}
In particular, $L$ contains no intersection point of two distinct invariant line components of $I(\mathcal F)$.
Moreover, if $H$ is taken as the line at infinity, the fixed point of the induced rational map corresponding to $p$ has multiplier
\begin{equation}
    \label{eq:integer-multiplier}
    g'(p)=k.
\end{equation}
\end{proposition}

\begin{proof}
Let $p$ be any complex tangency, and choose local coordinates with $p=(0,0)$ and $L=\{y=0\}$.
Since $L$ is not invariant, $q$ is not identically zero.
Suppose that $q$ vanishes to order $k\geq1$ at the origin.
If $p_0(0)\ne0$, the first term in \eqref{eq:tangency-identity} has order $k-1$, whereas the other two terms have order at least $k$.
This is impossible.
Hence $p_0(0)=0$, and since $q(0)=0$, the origin is a singular point of $\mathcal F$.

By Proposition~\ref{prop_nondegenerate_singularities}, this singular point is real and nondegenerate.
We may now choose real affine coordinates and a real saturated representative, retaining the notation above and keeping $L=\{y=0\}$.
In particular, $\det A\ne0$, where $A=DF(0)$.

Let $v=(1,0)^{\mathsf T}$ be a direction vector of $L$.
Since $L$ is a component of the inflection divisor, we have $E(tv)\equiv0$.
Taking the coefficient of $t^2$ and using \eqref{eq_quadratic_inflection}, we obtain
\[
    0=E_2(v)=\det(A)\det(v,Av).
\]
Since $\det A\ne0$, it follows that $\det(v,Av)=0$.
Hence $Av=\lambda v$ for some $\lambda$, so $L$ is an eigendirection of $A$.
Denoting the other eigenvalue by $\mu$, we have
\[
    A=
    \begin{pmatrix}
        \lambda&*\\
        0&\mu
    \end{pmatrix}.
\]
In particular, the second component of $Av=\lambda v$ gives $q'(0)=Q_x(0,0)=0$.
Since $L$ is not invariant, $q\not\equiv0$. Together with $q(0)=q'(0)=0$, this gives $2\leq k=\operatorname{ord}_0 q<\infty$.
Thus
\[
    p_0(x)=\lambda x+O(x^2), \qquad q(x)=c_kx^k+O(x^{k+1}),
\]
where $c_k\ne0$.

Since $2k>k+1$, the last term in \eqref{eq:tangency-identity} does not contribute to the coefficient of $x^{k+1}$.
Equating this coefficient to zero gives
\[
    c_k\lambda\bigl((k-1)\lambda+\mu\bigr)=0.
\]
Since $\lambda c_k\ne0$, this proves \eqref{eq:integer-eigenvalue}.

In particular, $\lambda$ and $\mu$ are real, nonzero and distinct.
Hence $E_2$ is a nonzero product of the two distinct linear factors corresponding to the eigendirections of $A$.
Since the inflection divisor is reduced, exactly two of its components pass through the origin.
One is $L$, and the other is an invariant line $H$.
Now take $H$ as the line at infinity.
A change of local coordinates conjugates the linear part, and a change of saturated representative scales both eigenvalues by the same nonzero factor.
Thus the ratio of the eigenvalue along $H$ to that on the normal quotient is $\mu/\lambda$.
By \eqref{eq:multiplier-eigenvalue}, we obtain
\[
    g'(p)=1-\frac{\mu}{\lambda}=k,
\]
which proves \eqref{eq:integer-multiplier}.

Finally, suppose that two distinct invariant line components of $I(\mathcal F)$ meet at a point of $L$.
This point is a singularity of $\mathcal F$ and hence a tangency with $L$, contradicting the uniqueness of the invariant line component through each tangency point.
\end{proof}

\subsection{Multipliers of Real Rational Maps}

The multiplier in \eqref{eq:integer-multiplier} is an integer greater than one.
We use the moment identities of Proposition~\ref{prop:fixed-point-moments} to show that such a multiplier cannot occur for the maps described below.

\begin{lemma}
\label{lem:integer-multiplier-obstruction}
Let $g$ be a real rational map of degree $n\geq4$ with $n+1$ distinct real fixed points, and suppose that every critical point is fixed.
If $g$ has exactly one noncritical fixed point, its multiplier is $n/(n-1)$.
If $g$ has exactly two noncritical fixed points, then any multiplier $k\geq2$ at either point satisfies $3<k<4$.
\end{lemma}

\begin{proof}
By Lemma~\ref{lem:fixed-point-count}, all fixed points of $g$ are simple, since there are $n+1$ distinct fixed points.

Suppose first that $g$ has only one noncritical fixed point, with multiplier $k$.
The remaining $n$ fixed points are critical and hence have multiplier zero.
The holomorphic index formula~\eqref{eq:holomorphic-fixed-point} in Theorem \ref{thm:holomorphic-fixed-point} gives
\(
    n+{1}/{(1-k)}=1,
\)
so that 
\(
    k={n}/{(n-1)}.
\)

Now suppose that there are two noncritical fixed points and that the multiplier $k$ at one of them satisfies $k\geq2$.
By a real M\"obius conjugacy, we may assume that these two fixed points are $0$ and $\infty$, with
\(
    g'(0)=k.
\)
Define
\(
    h=1/{(k-1)}\in(0,1],
\)
and let $C$ be the set of the $v=n-1\geq3$ distinct, nonzero real critical points.
For $c\in C$, write
\(
    \rho(c)=\deg_c g-1
\)
for its critical multiplicity.
By \eqref{eq:riemann-hurwitz}, we have
\begin{equation}
    \label{eq:case-III-total-critical-multiplicity}
    \sum_{c\in C}\rho(c)=2n-2=2v.
\end{equation}

For $c\in C$, set
\(
    \phi_c(z)={c}/{(c-z)}.
\)
Since $\phi_c(c)=\infty$, $\phi_c(0)=1$ and $\phi_c(\infty)=0$,
the fixed points $0$ and $\infty$ contribute $-h$ and $0$, respectively, to the moments of positive order in Proposition~\ref{prop:fixed-point-moments}.
For each $x\in C\setminus\{c\}$, the multiplier is zero, so its contribution to the $j$th moment is $\phi_c(x)^j$.
Applying Proposition~\ref{prop:fixed-point-moments} at $c$, with local degree $e=\rho(c)+1$, gives
\begin{equation}
    \label{eq:case-III-moment-conditions}
    \sum_{x\in C\setminus\{c\}}\phi_c(x)^j=h, \qquad 1\leq j\leq\rho(c)-1.
\end{equation}
Write
\[
    T_j(c)\coloneqq\sum_{x\in C\setminus\{c\}}\phi_c(x)^j.
\]
If $\rho(c)\geq4$, then
\(
    T_2(c)=T_3(c)=h\leq1.
\)
In particular, $|\phi_c(x)|\leq1$ for every $x\in C\setminus\{c\}$.
Since these points are finite and nonzero, we have $\phi_c(x)\notin\{0,1\}$.
Consequently,
\[
    \begin{aligned}
        0 =T_2(c)-T_3(c)=\sum_{x\in C\setminus\{c\}} \phi_c(x)^2(1-\phi_c(x))>0,
    \end{aligned}
\]
a contradiction.
Thus for every $c\in C$, $\rho(c)\leq3$.

Suppose first that there are $s\geq2$ critical points on one side of $0$.
Let $c$ be the farthest of these points from $0$. All summands in $T_1(c)$ are positive, and each of the other $s-1$ points on the same side of $0$ contributes more than $1$. Hence $T_1(c)>1$.
Thus the critical multiplicity of $c$ must be $1$, since otherwise \eqref{eq:case-III-moment-conditions} would give $T_1(c)=h\leq1$.

Among these $s$ points, only the one closest to $0$ can have critical multiplicity $3$.
Indeed, for any other such point $c$, there is a critical point $x$ strictly between $0$ and $c$, so $\phi_c(x)>1$ and hence $T_2(c)>1$.
If $\rho(c)\geq3$, this contradicts $T_2(c)=h\leq1$.
It follows that the sum of the critical multiplicities of these $s$ points is at most
\(
    3+2(s-2)+1=2s.
\)

If $c$ is the only critical point on its side of $0$, then all other critical points have the opposite sign, so
$0<\phi_c(x)<1$ for every $x\in C\setminus\{c\}$.
Consequently, $T_2(c)<T_1(c)$, and \eqref{eq:case-III-moment-conditions} shows that $\rho(c)\leq2$.
Thus the same bound $2s$ holds when $s=1$.

If all points of $C$ had the same sign, the point $c$ closest to $0$ would have $T_1(c)<0$ and hence critical multiplicity $1$.
The preceding bound would then be strict, contradicting \eqref{eq:case-III-total-critical-multiplicity}.
Hence both signs occur.

Since the upper bounds on the two sides of $0$ add up to $2v$, equality in \eqref{eq:case-III-total-critical-multiplicity} forces both bounds to be attained.
Let
\(
    c<0<d
\)
be the negative and positive critical points closest to $0$, respectively.
Each of these points has critical multiplicity $3$ if there is another critical point of the same sign, and $2$ otherwise.
By \eqref{eq:case-III-moment-conditions} and the inequality $T_2<T_1$ in the singleton case, we obtain
\begin{equation}
    \label{eq:case-III-closest-moments}
    T_1(c)=T_1(d)=h,\qquad T_2(c),T_2(d)\leq h.
\end{equation}

The functions $\phi_c$ and $\phi_d$ satisfy the partial fraction identity
\[
    \phi_c(z)\phi_d(z) =\phi_d(c)\phi_c(z)+\phi_c(d)\phi_d(z).
\]
In particular, we have
\(
    \phi_c(d)+\phi_d(c)=1.
\)
Set
$a=\phi_c(d)$ and $b=\phi_d(c)$.
Since $c<0<d$, we have $a,b>0$ and $a+b=1$.
Write $\sum'$ for summation over $C\setminus\{c,d\}$.
Summing the partial fraction identity and using \eqref{eq:case-III-closest-moments}, we obtain
\begin{align*}
    \sum'\phi_c(x)\phi_d(x) =b(h-a)+a(h-b)=h-2ab.
\end{align*}
Every remaining point lies outside $[c,d]$, so $\phi_c(x)$ and $\phi_d(x)$ have opposite signs.
Since $v=n-1\geq3$, the sum is nonempty, and hence
\(h<2ab\leq\frac12,\)
where the last inequality follows from $a+b=1$.
On the other hand, the quadratic form $s^2+st+t^2$ is positive definite.
Therefore,
\begin{align*}
    0 &<\sum' \bigl(\phi_c(x)^2+\phi_c(x)\phi_d(x)+\phi_d(x)^2\bigr)\\
    &=T_2(c)+T_2(d)+h-(a+b)^2\\
    &=T_2(c)+T_2(d)+h-1\\
    &\leq3h-1.
\end{align*}
It follows that $h>1/3$.
Together with $h<1/2$, this gives $1/3<h<1/2$ and hence $3<k<4$.
\end{proof}

\section{Proof of the Main Theorem}

We first reduce the proof of Theorem~\ref{main_result} to the study of projective foliations of degree $n$ with at least $3n-1$ distinct real invariant lines.

\begin{proposition}\label{prop:reduction}
Suppose that system~\eqref{planar_system} has degree $n\geq2$ and that $3n-2\leq N(P,Q)<\infty$.
Then $P$ and $Q$ are coprime in $\mathbb C[x,y]$, the associated foliation $\mathcal F$ has projective degree $n$, and
\begin{equation}
    \label{residual_line_decomposition}
    I(\mathcal F)=L_\infty+\sum_{i=1}^{3n-2}L_i+L,
\end{equation}
where $L_\infty,L_1,\ldots,L_{3n-2}$ are distinct real invariant lines and $L$ is a real projective line that may coincide with one of them.
\end{proposition}

\begin{proof}
Suppose first that $\gcd(P,Q)\ne1$ in $\mathbb C[x,y]$.
Let $S$ be their greatest common divisor, normalized to have leading coefficient one with respect to a fixed monomial order.
Since $P,Q\in\mathbb R[x,y]$, the conjugate $\overline S$ is also a greatest common divisor with leading coefficient one.
By uniqueness, $\overline S=S$, so $S\in\mathbb R[x,y]$.
Set $s=\deg S\geq1$ and write
\[
    P=SP_0,\qquad Q=SQ_0,
\]
where $P_0,Q_0\in\mathbb R[x,y]$ are coprime in $\mathbb C[x,y]$.
The reduced system
\[
    \dot x=P_0(x,y),\qquad \dot y=Q_0(x,y)
\]
has degree $n-s$.
Let $\ell=ax+by+c=0$ be an invariant line of the original system.
Its invariance implies
\[
    \ell\mid aP+bQ=S(aP_0+bQ_0).
\]
Since $\ell$ is irreducible, either $\ell$ divides $S$ or it defines an invariant line of the reduced system.
The number of distinct real linear factors of $S$ is at most $s$.
Moreover, the reduced system has finitely many invariant straight lines, since every invariant line of it is also invariant for the original system.
The reduced system cannot have degree zero, as a nonzero constant vector field has infinitely many invariant parallel lines.
Hence $n-s\geq1$, and Lemma~\ref{lem1} gives
\[
    N(P,Q)\leq s+N(P_0,Q_0)\leq s+3(n-s)-1\leq3n-3,
\]
contrary to our assumption. Thus $P$ and $Q$ are coprime in $\mathbb C[x,y]$.

By Proposition~\ref{degree_and_infinity}, the projective degree $d$ is either $n$ or $n-1$.
In either case the saturated form, $\Omega_0$ or $\Omega_0/Z$, restricts to $\omega$ in the chart $Z=1$.
Thus $E_\Omega=E\not\equiv0$ by Lemma~\ref{lem1}, and \eqref{affine_projective_inflection} gives $\Delta\not\equiv0$.
Choose $3n-2$ distinct real affine invariant lines and denote their projective closures by $L_1,\ldots,L_{3n-2}$.
Each $L_i$ is a component of $I(\mathcal F)$, so
\[
    3n-2\leq\deg I(\mathcal F)=3d.
\]
It follows that $d=n$, and hence $L_\infty$ is invariant by Proposition~\ref{degree_and_infinity}.

The compatible lift $\mathcal V=\widehat P\partial_X+\widehat Q\partial_Y$ has real coefficients, so $\Delta$ is real by \eqref{projective_inflection_polynomial}.
Dividing $\Delta$ by the product of the real linear forms defining $L_\infty,L_1,\ldots,L_{3n-2}$ gives a real homogeneous polynomial of degree one.
Its zero set is the line $L$ in \eqref{residual_line_decomposition}.
\end{proof}

The next three lemmas deal with three cases for $L$ in \eqref{residual_line_decomposition}.
Throughout these lemmas, $\mathcal F$ denotes a projective foliation of degree $n$ on $\mathbb{CP}^2$ defined over $\mathbb R$, with $\Delta\not\equiv0$.

\begin{lemma}
\label{lem:reduced-arrangement}
If $I(\mathcal F)$ is the sum of $3n$ distinct real invariant lines, then $n\in\{1,2,3,5\}$.
\end{lemma}

\begin{proof}
Let $\mathcal A$ be the arrangement formed by the components of $I(\mathcal F)$.
Fix $H\in\mathcal A$ and take it as the line at infinity.
By Proposition~\ref{prop_nondegenerate_singularities}, all complex singular points of $\mathcal F$ are real and nondegenerate.
By Section~\ref{subsec:invariant-charts}, the singular points on $H$ are precisely the fixed points of the induced rational map of degree $n$, and all these fixed points are simple.
Lemma~\ref{lem:fixed-point-count} therefore gives exactly $n+1$ distinct real singular points on $H$.

By Lemma~\ref{lem_local_order}, the inflection divisor has multiplicity at least two at every singular point.
Since it is reduced, at least two of its components pass through each such point.
Thus every singular point on $H$ lies on another line of $\mathcal A$.
Conversely, every such intersection is a singular point.

It follows that every line of the arrangement intersects the other lines in exactly $n+1$ distinct points.
Thus the arrangement satisfies the Hirzebruch property.
The conclusion follows from Proposition~\ref{prop:panov-real-arrangements}.
\end{proof}

\begin{remark}
Recall that a foliation of degree $n$ on $\mathbb{CP}^2$ is called \emph{reduced convex} if its inflection divisor is the sum of $3n$ distinct invariant lines.
Panov~\cite[Section~5]{Panov2018} observed that the arrangement formed by all invariant lines of such a foliation satisfies the Hirzebruch property.
When all these lines are real, this observation and Panov's classification~\cite[Theorem~1.1]{Panov2018} yield Lemma~\ref{lem:reduced-arrangement} directly.
\end{remark}

\begin{lemma}\label{lem:repeated-line}
If a real invariant line $L$ occurs with multiplicity two in $I(\mathcal F)$, then $\mathcal F$ has at most $2n$ distinct real invariant projective lines.
\end{lemma}

\begin{proof}
Take $L$ as the line at infinity.
By Section~\ref{subsec:invariant-charts}, the induced affine vector field $F=(P,Q)^{\mathsf T}$ has degree $n$ and its components are coprime.
Let $F_n=(P_n,Q_n)^{\mathsf T}$ be its homogeneous part of degree $n$ and let $E$ be its affine inflection polynomial.
Since $L$ has multiplicity two, \eqref{infinity_inflection_multiplicity} gives $\deg E=3n-2$.

Writing $z=(x,y)^{\mathsf T}$ and using Euler's identity \( DF_nz=nF_n, \) we obtain
\[
    \begin{aligned}
        0=E_{3n-1} &=\det(F_n,DF_n\cdot F_n)=\frac1n\det(z,F_n)\det(DF_n).
    \end{aligned}
\]
By Section~\ref{subsec:invariant-charts}, $F_n$ is nonradial, so $\det(z,F_n)\not\equiv0$.
It follows that \(\det(DF_n)\equiv0\).

We claim that $P_n$ and $Q_n$ are proportional.
After a real linear change of coordinates, we may assume that $P_n\not\equiv0$.
Euler's identity gives
\[
    \det(DF_n)(1,t) =nP_n(1,t)^2\frac{d}{dt} \left(\frac{Q_n(1,t)}{P_n(1,t)}\right).
\]
Thus $Q_n/P_n$ is constant, and hence \( Q_n=cP_n\) for some real constant $c$.
Replacing $y$ by $y-cx$, we may further assume that \( P_n\not\equiv0\) and \( Q_n\equiv0. \)
Since $E\not\equiv0$, we have $Q\not\equiv0$.
A horizontal invariant line $y=c_0$ requires \( Q(x,c_0)\equiv0\).
Thus its equation divides $Q$.
There are therefore at most \( \deg Q\leq n-1 \) horizontal invariant lines.

Now fix a nonhorizontal direction and write the distinct invariant lines in this direction as $ax+by+c_j=0$, $1\leq j\leq m$, where $a\ne0$.
Invariance implies
\[
    \prod_{j=1}^m(ax+by+c_j)\mid aP+bQ.
\]
Comparing the highest homogeneous terms and using $Q_n\equiv0$, we obtain
\(
     (ax+by)^m
\)
divides $P_n$.
The factors corresponding to distinct directions are pairwise nonproportional.
Hence the product of the corresponding powers divides $P_n$, whose degree is $n$.
Consequently, there are at most $n$ nonhorizontal invariant lines altogether.

There are thus at most $(n-1)+n=2n-1$ distinct real affine invariant lines.
Including $L$ gives the bound of $2n$.
\end{proof}

\begin{lemma}\label{lem:residual-invariant}
Suppose that $n\geq6$ and that $I(\mathcal F)$ is the sum of $3n$ distinct real lines.
If $3n-1$ of these lines are invariant, then so is the remaining line.
\end{lemma}

\begin{proof}
Suppose, to the contrary, that the remaining line $L$ is not invariant.
Choose a tangency point $p$ on $L$, which exists because the tangency polynomial $T_L$ has positive degree.
By Proposition~\ref{prop:tangency-eigenvalues}, exactly one invariant line $H$ passes through $p$.
Take $H$ as the line at infinity and write the induced affine vector field as
\[
    F=(P,Q)^{\mathsf T}=F_n+F_{n-1}+\cdots+F_0,
    \qquad F_n=(P_n,Q_n)^{\mathsf T}.
\]
There are exactly $3n-2$ distinct real affine invariant lines.
By Proposition~\ref{prop_nondegenerate_singularities} and Section~\ref{subsec:invariant-charts}, $P_n,Q_n$ have no common projective zero.
Consequently,
\[
    g:\mathbb{CP}^1\longrightarrow\mathbb{CP}^1,
    \qquad [x:y]\longmapsto[P_n(x,y):Q_n(x,y)]
\]
is a real rational map of degree $n$ fixing $p$.
If $k$ is the tangency multiplicity at $p$, Proposition~\ref{prop:tangency-eigenvalues} gives
\begin{equation}
    \label{eq:case-III-integer-multiplier}
    g'(p)=k\in\mathbb Z,\qquad k\geq2.
\end{equation}
We shall obtain a contradiction from Lemma~\ref{lem:integer-multiplier-obstruction}.

Group the affine invariant lines into $r$ nonempty parallel families
\[
    \ell_i(x,y)=b_{ij},\qquad 1\leq i\leq r,\quad 1\leq j\leq m_i,
\]
where the $\ell_i$ are pairwise nonproportional homogeneous linear forms and the $b_{ij}$ are distinct within each family.
Then $\sum_{i=1}^r m_i=3n-2$.
Let $q_i\in H$ be the point corresponding to the direction $\ell_i=0$.
These are distinct real fixed points of $g$, and none equals $p$, by Proposition~\ref{prop:tangency-eigenvalues}.
Lemma~\ref{lem:fixed-point-count} therefore gives $r\leq n$.

For a linear form $\ell$, write $\ell(F)$ for its derivative along $F$.
Invariance of each family implies
\begin{equation}
    \label{eq:case-III:invariance}
    \prod_{j=1}^{m_i}(\ell_i-b_{ij})\mid\ell_i(F),
\end{equation}
and comparison of the highest homogeneous terms yields $\ell_i^{m_i}\mid\ell_i(F_n)$.
Choose a linear form $\eta_i$ independent of $\ell_i$.
In the coordinate $\ell_i/\eta_i$ at $q_i$, the map $g$ is represented by $\ell_i(F_n)/\eta_i(F_n)$, whose denominator is nonzero at $q_i$.
Thus $\deg_{q_i}g\geq m_i$, and the Riemann--Hurwitz formula gives
\begin{equation}
    \label{eq:case-III-ramification}
    2n-2
    =\sum_{a\in\mathbb{CP}^1}(\deg_a g-1)
    \geq\sum_{i=1}^r(m_i-1)
    =3n-2-r
    \geq2n-2.
\end{equation}
Equality throughout shows that $r=n$, that $\deg_{q_i}g=m_i$ for every $i$, and that there are no critical points outside $\{q_1,\ldots,q_n\}$.
The points $p,q_1,\ldots,q_n$ are therefore all the fixed points of $g$; they are real and simple by Lemma~\ref{lem:fixed-point-count}.
Every critical point is fixed, whereas $p$ is noncritical.
The equality of local degrees also gives
\begin{equation}
    \label{eq:case-III-normal-divisibility}
    \ell_i^{m_i}\mid\ell_i(F_n),\qquad
    \ell_i^{m_i+1}\nmid\ell_i(F_n).
\end{equation}
It remains to show that at most one of the parallel families consists of a single line.
For this we center the families simultaneously.
Write the affine equation of $L$ as $\ell_L+c_L=0$, with $\ell_L$ homogeneous linear.

We claim that a single real translation of the affine coordinates makes
\[
    F_{n-1}=0,\qquad
    \sum_{j=1}^{m_i}b_{ij}=0\quad(1\leq i\leq n),\qquad
    c_L=0.
\]
By \eqref{eq:case-III:invariance}, write
\[
    \ell_i(F)=R_i\prod_{j=1}^{m_i}(\ell_i-b_{ij}),
    \qquad \sigma_i=\sum_{j=1}^{m_i}b_{ij},
\]
where $\deg R_i\leq n-m_i$.
Comparison of homogeneous terms gives
\begin{equation}
    \label{eq:centering-comparison}
    \begin{aligned}
        \ell_i(F_n)&=\ell_i^{m_i}(R_i)_{n-m_i},\\
        \ell_i(F_{n-1})&=\ell_i^{m_i}(R_i)_{n-m_i-1}
        -\sigma_i\ell_i^{m_i-1}(R_i)_{n-m_i},
    \end{aligned}
\end{equation}
where $(R_i)_j$ denotes the homogeneous part of degree $j$ and is taken to be zero for $j<0$.
By \eqref{eq:case-III-normal-divisibility},
\(
    \ell_i\nmid(R_i)_{n-m_i}.
\)
The normal components under $\ell_i$ of $F_{n-1}$, $\partial_xF_n$ and $\partial_yF_n$ are all divisible by $\ell_i^{m_i-1}$, by \eqref{eq:centering-comparison} and differentiation.
Taking $\ell_i$ as the first coordinate, we see that the determinant of any two of these vectors has the same divisibility.
Since the $\ell_i$ are pairwise nonproportional, their multiplication
\(
    D\coloneqq\prod_{i=1}^n\ell_i^{m_i-1}
\)
with degree
\(
    \sum_{i=1}^n(m_i-1)=2n-2
\)
divides
\(
    J\coloneqq\det(\partial_xF_n,\partial_yF_n),
    \det(F_{n-1},\partial_yF_n),
\)
and
\(
\det(\partial_xF_n,F_{n-1}).
\)
All three determinants have degree at most $2n-2$, so each is a constant multiple of $D$.
Moreover, Euler's identity gives
\[
    J(1,t)=nP_n(1,t)^2
    \frac{d}{dt}\left(\frac{Q_n(1,t)}{P_n(1,t)}\right).
\]
Since $g$ is nonconstant, $J\not\equiv0$.
Cramer's rule over $\mathbb R(x,y)$ therefore gives constants $a_0,b_0\in\mathbb R$ such that
\(
    F_{n-1}=a_0\partial_xF_n+b_0\partial_yF_n.
\)
Replacing $F(x,y)$ by $F(x-a_0,y-b_0)$ leaves $F_n$ unchanged and makes its homogeneous part of degree $n-1$ equal to
\[
    F_{n-1}-a_0\partial_xF_n-b_0\partial_yF_n=0.
\]
Retain the same notation for the translated data.
Equation~\eqref{eq:centering-comparison} now gives
\(
    \ell_i(R_i)_{n-m_i-1}=\sigma_i(R_i)_{n-m_i}.
\)
Since $\ell_i\nmid(R_i)_{n-m_i}$, it follows that $\sigma_i=0$ for every $i$.
Let $E$ be the affine inflection polynomial of $F$, and put
\[
    \mathscr A=\prod_{i=1}^n\prod_{j=1}^{m_i}(\ell_i-b_{ij}),
    \qquad N=3n-2.
\]
The vanishing of the sums $\sigma_i$ implies $\mathscr A_{N-1}=0$.
The reduced decomposition of $I(\mathcal F)$, together with \eqref{affine_projective_inflection}, gives
\(
     E=C_E\mathscr A(\ell_L+c_L)
\)
for some constant $C_E\ne0$.
Every contribution of degree $N=3n-2$ to $E=\det(F,DF\cdot F)$ involves $F_{n-1}$ or $DF_{n-1}$, and hence vanishes.
Comparing the homogeneous parts of degree $N$ in the factorization above, we obtain
\[
    0=E_N
    =C_E\bigl(c_L\mathscr A_N+\ell_L\mathscr A_{N-1}\bigr)
    =C_Ec_L\mathscr A_N.
\]
As $\mathscr A_N=\prod_{i=1}^n\ell_i^{m_i}\not\equiv0$, we conclude that $c_L=0$.
This proves the claim.

The translation in the claim leaves $F_n$, and hence $g$, unchanged.
In the resulting coordinates, the line in any singleton family passes through the origin, as does $L$.
If there were two singleton families, their lines would therefore intersect on $L$, contrary to Proposition~\ref{prop:tangency-eigenvalues}.
Thus at most one index $i$ satisfies $m_i=1$.
Since the fixed points of $g$ are $p,q_1,\ldots,q_n$, with $\deg_p g=1$ and $\deg_{q_i}g=m_i$, the number $u$ of noncritical fixed points is
\begin{equation*}
    u=1+\#\{i:m_i=1\}\in\{1,2\}.
\end{equation*}
Lemma~\ref{lem:integer-multiplier-obstruction} now gives $g'(p)=n/(n-1)<2$ if $u=1$, and $3<g'(p)<4$ if $u=2$.
Both conclusions contradict \eqref{eq:case-III-integer-multiplier}.
\end{proof}

Finally, we give the proof of Theorem~\ref{main_result}.
\begin{proof}[Proof of Theorem~\ref{main_result}]
Suppose that a system of degree $n\geq6$ satisfies $3n-2\leq N(P,Q)<\infty$.
By Proposition~\ref{prop:reduction}, the inflection divisor of the associated foliation has the form \eqref{residual_line_decomposition}.
If $L$ coincides with one of the $3n-1$ invariant lines, Lemma~\ref{lem:repeated-line} gives $3n-1\leq2n$, a contradiction.
Thus all $3n$ lines are distinct.
Lemma~\ref{lem:residual-invariant} shows that $L$ is invariant, and Lemma~\ref{lem:reduced-arrangement} then gives $n\in\{1,2,3,5\}$, contrary to $n\geq6$.
Hence $\alpha(n)\leq3n-3$.
\end{proof}

\section{Discussion and Further Questions}
Theorem~\ref{main_result} improves the classical upper bound for $\alpha(n)$ from $3n-1$ to $3n-3$ for every $n\geq6$.
Combining this result with the lower bounds recalled in Table~\ref{table} and the exact values in Corollary~\ref{corollary}, we obtain the updated bounds shown in Table~\ref{tab:updated-bounds}.
\begin{table}[!htbp]
    \centering
    \small
    \setlength{\tabcolsep}{3pt}
    \begin{tabular*}{\textwidth}{@{\extracolsep{\fill}}*{10}{c}@{}}
        \toprule
        $n$ & $2$ & $3$ & $4$ & $5$ & $6$ & $7$ & $8$ & $9$ & $10$ \\
        $\alpha(n)$ & $5$ & $8$ & $9$ & $14$
        & $\textcolor{blue}{15}$ & $\textcolor{blue}{18}$
        & $[19,\textcolor{blue}{21}]$ & $\textcolor{blue}{24}$
        & $[25,\textcolor{blue}{27}]$ \\
        \midrule
        $11$ & $12$ & $13$ & $14$ & $15$ & $16$ & $17$ & $18$ & $19$ & $20$ \\
        $\textcolor{blue}{30}$ & $[31,\textcolor{blue}{33}]$
        & $[32,\textcolor{blue}{36}]$ & $[33,\textcolor{blue}{39}]$
        & $[36,\textcolor{blue}{42}]$ & $[37,\textcolor{blue}{45}]$
        & $[38,\textcolor{blue}{48}]$ & $[39,\textcolor{blue}{51}]$
        & $[42,\textcolor{blue}{54}]$ & $[43,\textcolor{blue}{57}]$ \\
        \bottomrule
    \end{tabular*}
    \captionsetup{position=bottom,width=0.85\textwidth,
        justification=justified,singlelinecheck=false}
    \caption{Updated bounds for $\alpha(n)$ in degrees $2$ through $20$. 
    New exact values and improved upper bounds are shown in blue.
    $[a,b]$ denotes $a\leq\alpha(n)\leq b$.}
    \label{tab:updated-bounds}
\end{table}
As Table~\ref{tab:updated-bounds} shows, the first three even degrees for which $\alpha(n)$ remains unknown are $n=8,10,12$.
In each of these degrees, the known lower and upper bounds differ by exactly two.
This leads us to the following conjecture.

\begin{conjecture}\label{conj:small-degrees} 
    $\alpha(8)=19$,  $\alpha(10)=25$ and $\alpha(12)=31$.
\end{conjecture}

We next turn to the asymptotic behavior of $\alpha(n)$.
Art\'es, Gr\"unbaum and Llibre~\cite[Question~2]{AGL1998} asked whether
\[
    \lim_{n\to\infty}\frac{\alpha(n)}{n}=2.
\]
To measure the deficit of $\alpha(n)$ from $3n$, set \( \beta(n)\coloneqq3n-\alpha(n). \)
In this notation, the part of their question concerning $\alpha(n)$ is equivalent to asking whether
\[
    \lim_{n\to\infty}\frac{\beta(n)}{n}=1.
\]
The exact values currently known give
\[
    \beta(n)=
    \begin{cases}
        1, & n\in\{2,3,5\},\\
        3, & n\in\{4,6,7,9,11\}.
    \end{cases}
\]
If Conjecture~\ref{conj:small-degrees} holds, then \(\beta(n)=5\) for \(n\in\{8,10,12\}\).
In view of these values, it is natural to ask how $\beta(n)$ grows as $n$ increases.

\begin{problem}
Is the sequence $\{\beta(n)\}_{n\geq2}$ bounded?
\end{problem}

A positive answer would imply
\[
    \lim_{n\to\infty}\frac{\alpha(n)}{n}=3.
\]
More generally, this limit is equivalent to \(\beta(n)=o(n)\).
Thus, even if $\beta(n)$ is unbounded, it may still grow sublinearly, leading to the same asymptotic limit.
It is therefore also important to understand whether the deficit has a positive linear growth rate.

On the other hand, the lower bound in \cite[Corollary~2]{AGL1998}, together with Theorem~\ref{main_result}, yields
\[
    2\leq \liminf_{n\to\infty}\frac{\alpha(n)}{n} \leq \limsup_{n\to\infty}\frac{\alpha(n)}{n} \leq3.
\]
This leaves two natural questions concerning the asymptotic behavior of $\alpha(n)$.

\begin{problem}
Does \( \lim_{n\to\infty}\frac{\alpha(n)}{n} \) exist?
\end{problem}

\begin{problem}
Is \( \limsup_{n\to\infty}\frac{\alpha(n)}{n}<3? \)
Equivalently, does there exist a constant $c>0$ such that \( \beta(n)\geq cn \) for all sufficiently large $n$?
\end{problem}

\section*{Acknowledgements}
The authors thank Professor Guangfeng Dong and Professor Jianfeng Huang of Jinan University for useful comments and suggestions which help us to improve both mathematics and presentations of this paper.

This work is supported by the NNSF of China (No. 12371183 and No. 124B2006).

\section*{Author Contributions}
\noindent 
\textbf{Renhao Tian:} Writing-review \& editing, Writing-original draft, Methodology.\\
\textbf{Shiwen Zhang:} Writing-review \& editing, Methodology.\\
\textbf{Yulin Zhao:} Writing-review \& editing, Validation, Methodology.

\section*{Data Availability}
No datasets were generated or analysed during the current study.

\section*{Conflict of Interests}
The authors declare that they have no conflict of interests regarding the publication of this paper.

\section*{Declaration on the Use of AI}
The mathematical arguments and proofs presented in this paper were developed by the authors. 
During the preparation of the manuscript, the authors used ChatGPT and DeepSeek to help identify potential errors and gaps in the proofs. 
All mathematical arguments were independently verified by the authors, who take full responsibility for the content of the manuscript.

\end{document}